\pdfoutput=1
\documentclass[11pt,a4paper]{article}

\usepackage[utf8]{inputenc}
\usepackage[T1]{fontenc}
\usepackage[margin=1in]{geometry}
\usepackage{amsmath,amssymb,mathtools}
\usepackage{graphicx}
\usepackage{float}
\usepackage{enumitem}
\usepackage{xcolor}
\usepackage{listings}
\usepackage{upquote}
\usepackage[colorlinks=true,linkcolor=blue!70!black,citecolor=blue!70!black,urlcolor=blue!70!black]{hyperref}

\definecolor{codebg}{HTML}{F8FAFC}
\definecolor{codeframe}{HTML}{CBD5E1}
\definecolor{codekw}{HTML}{1D4ED8}
\definecolor{codestr}{HTML}{047857}
\definecolor{codecmt}{HTML}{64748B}

\lstdefinestyle{pycode}{
  language=Python,
  backgroundcolor=\color{codebg},
  frame=single,
  rulecolor=\color{codeframe},
  basicstyle=\ttfamily\small,
  keywordstyle=\color{codekw}\bfseries,
  stringstyle=\color{codestr},
  commentstyle=\color{codecmt}\itshape,
  showstringspaces=false,
  breaklines=true,
  columns=fullflexible,
  xleftmargin=4pt,
  xrightmargin=4pt,
  aboveskip=8pt,
  belowskip=8pt
}

\newcommand{\Dk}{D_t^{(k)}}

\title{\texttt{invheat}: An Open-Source Python Package for Direct and Inverse Problems in Classical and Fractional Heat Equations}

\author{
  Durdimurod K.~Durdiev$^{1}$, Halim Turdiev$^{1}$, Dilshod Durdiev$^{2}$\\[6pt]
  \small $^{1}$Bukhara Branch of V.\,I.\ Romanovskiy Institute of Mathematics,\\[-1pt]
  \small Academy of Sciences of the Republic of Uzbekistan, Bukhara, Uzbekistan\\
  \small $^{2}$Technical University of Darmstadt, Darmstadt, Germany\\[4pt]
  \small Open-Source Repository: \url{https://github.com/durdiev15/inverse_pde_solver}
}

\date{}

\begin{document}
\maketitle

\begin{abstract}
Many real materials---such as porous rocks, polymers, biological tissues, and layered composites---do not conduct heat instantly as classical Fourier theory predicts. Instead, their temperature evolution depends on past history and is modeled by partial differential equations (PDEs) with Caputo, mobile/immobile, tempered, or general convolution-type time derivatives. In experimental science and engineering, we frequently face the \emph{inverse problem}: we know the form of the heat equation and record temperature or flux at a sensor, and we want to recover an unknown time-dependent reaction rate $q(t)$ or an internal heat source $f(t)$. While the mathematical theory of these inverse problems is rich and active, researchers have lacked a lightweight, general-purpose software library to solve them without writing custom code for every kernel and boundary condition.

In this paper, we present \texttt{invheat} (\texttt{v0.1.2}), a pure-Python (NumPy/SciPy) package for direct and inverse 1D classical and nonlocal-in-time heat equations focused on time-dependent coefficients and sources. The package handles five memory-kernel families, arbitrary linear boundary conditions (Dirichlet, Neumann, Robin), and seven time-series sensor observation types (interior point, weighted spatial integral, boundary temperatures, boundary fluxes, and custom linear functionals). Exact gradients of the Tikhonov-regularized misfit functional are computed in just two $\mathcal{O}(N_x)$ tridiagonal PDE sweeps---one forward in time and one backward discrete adjoint sweep---avoiding slow finite-difference sensitivity loops. We verify \texttt{invheat} against exact analytical benchmarks across multiple kernels, noisy measurements, and simultaneous two-sensor recovery of $(q(t), f(t))$. Source code, tutorials, and interactive notebooks are freely available at \url{https://github.com/durdiev15/inverse_pde_solver}.
\end{abstract}


\section{Introduction and Motivation}\label{sec:intro}

\subsection{Why classical heat diffusion is often not enough}

In introductory physics and engineering, heat conduction in a one-dimensional rod or slab is described by the classical parabolic heat equation $u_t - \kappa u_{xx} = F(x,t)$. This equation assumes that heat flux responds instantly to a temperature gradient. For homogeneous metals at normal time scales, that assumption works remarkably well.

However, many modern materials are neither homogeneous nor memoryless. When heat or mass travels through porous groundwater aquifers, fractured rock, viscoelastic polymers, biological tissues, or layered composite structures, energy becomes temporarily trapped inside microscopic pores and across material interfaces. As a result, the rate of temperature change at time $t$ depends not only on the current state, but also on the history of states from $0$ up to $t$. Mathematically, the ordinary time derivative $\partial_t u$ is replaced by a convolutional (generalized fractional) time derivative
\begin{equation}\label{eq:conv_deriv}
(\Dk u)(x,t) = \frac{\partial}{\partial t}\int_0^t k(t-\tau)\bigl(u(x,\tau) - u(x,0)\bigr)\,d\tau,
\end{equation}
governed by a memory kernel $k(t)$ \cite{Kochubei2011,LuchkoYamamoto2020}. Depending on the choice of $k(t)$, equation~\eqref{eq:conv_deriv} recovers the classical heat equation, the pure Caputo subdiffusion equation of order $\alpha \in (0,1)$, the fractional mobile/immobile transport equation \cite{Schumer2003} (which separates fast conduction pathways from slow trapped zones), and tempered fractional models \cite{SabzikarMeerschaertChen2015} (where power-law memory gradually fades at long times).

\subsection{Why we need inverse problem solvers}

Solving the \emph{direct} (forward) problem is straightforward once every material parameter and heat source is known: we prescribe initial and boundary conditions and march forward in time to find the temperature field $u(x,t)$.

In real experiments, we rarely have that luxury. Key physical quantities inside the domain are often impossible or unsafe to measure directly:
\begin{itemize}[leftmargin=1.6em]
  \item \emph{Unknown time-dependent reaction or heat-loss rate $q(t)$:} During chemical reactions, phase transitions, perfusion in living tissue, or time-varying convective heat transfer from a thin structure, a coefficient $q(t)$ multiplying $u(x,t)$ changes over time and must be inferred indirectly from temperature or flux readings.
  \item \emph{Unknown internal heat source $f(t)$:} Inside a sealed thermal or chemical reactor, internal reactions or electrical heating generate energy over time. When inserting an internal probe is impractical or unsafe, engineers rely on an external wall thermometer or heat-flux gauge to reconstruct the time-varying heat generation $f(t)$ and the interior temperature field $u(x,t)$.
\end{itemize}

All of these tasks are \emph{inverse problems}: instead of computing effects from known causes, we use partial sensor observations to reconstruct hidden causes. Because heat diffusion smooths out sharp fluctuations, inverse heat problems are mathematically \emph{ill-posed} \cite{Prilepko2000}---even tiny measurement noise in a sensor reading can produce wild, unphysical oscillations in the recovered coefficient unless proper regularization is applied.

\subsection{Bridging mathematical theory and practical software}

Over the past three decades, the mathematical theory of inverse problems for classical and fractional diffusion equations has grown into a deep and rigorous field. For classical parabolic equations, foundational existence and uniqueness results for recovering time-dependent coefficients from pointwise or integral overdetermination conditions were established by Cannon, Lin, and Wang \cite{CannonLinWang1991} and Prilepko, Orlovsky, and Vasin \cite{Prilepko2000}. Following the tutorial survey by Jin and Rundell \cite{JinRundell2015} and the operator framework of Sakamoto and Yamamoto \cite{SakamotoYamamoto2011}, intense research focused on anomalous subdiffusion.

In particular, a substantial body of analytical work has developed the theory of inverse coefficient, source, and kernel identification problems for fractional diffusion and diffusion-wave equations \cite{Durdiev2021,DurdievRahmonovBozorov2021,DurdievDurdiev2023,DurdievJumaev2023LJM,DurdievJumaev2023RM,Durdiev2025Book,DurdievRahmonov2026,DTR2026}. By combining eigenfunction expansions, properties of Mittag-Leffler and relaxation functions, Volterra integral equation reductions, and Banach fixed-point arguments, these studies---together with important contributions by Fujishiro and Kian \cite{FujishiroKian2016}, Bazhlekova \cite{Bazhlekova2021}, Ma and Sun \cite{MaSun2023}, and the recent monographs \cite{Durdiev2025Book,Zhou2024}---established clear conditions under which unknown time-dependent coefficients $q(t)$ and sources $f(t)$ exist, are unique, and depend stably on pointwise, boundary, or integral observations.

Despite this strong theoretical foundation, a practical gap has remained for students, applied mathematicians, and engineers: \emph{there has been no easy-to-use, open-source Python package dedicated to solving these classical and fractional inverse PDE problems out of the box.} Typically, when a researcher wants to test a new overdetermination condition, compare a Caputo kernel against a classical or mobile/immobile model, or add $5\%$ sensor noise, they have to write a one-off script from scratch, re-derive boundary stencils, and rely on slow finite-difference gradient approximations.

We built \texttt{invheat} to close this gap. Our design goals are simplicity, mathematical exactness, and speed:
\begin{enumerate}[leftmargin=1.8em]
  \item One unified equation, modular building blocks: A user defines a grid (\texttt{Domain1D}), picks a memory kernel (\texttt{Kernel}), specifies left and right boundary conditions (\texttt{BC}), attaches one or more physical sensors (\texttt{Observation}), and calls \texttt{solve\_q}, \texttt{solve\_f}, or \texttt{solve\_qf}.
  \item Fast exact discrete adjoint gradients: Rather than perturbing $K$ parameters one by one (which costs $K+1$ PDE solves per iteration), \texttt{invheat} differentiates the exact discrete L1 forward scheme using Lagrange multipliers. Every cost-and-gradient evaluation requires only \emph{one} forward tridiagonal solve and \emph{one} backward adjoint solve.
  \item Built-in noise stabilization and publication plotting: Coarse-grid linear parameterization ($K \ll N_t$) combined with $L^2$, $H^1$, or $H^2$ Tikhonov regularization tames experimental noise, while built-in plotting routines (\texttt{plot\_summary}, \texttt{plot\_coefficient}, \texttt{plot\_comparison}, \texttt{plot\_field}, \texttt{plot\_convergence}) generate clean, journal-ready figures in a single line.
  \item Zero heavy dependencies: \texttt{invheat} runs purely on \texttt{numpy} and \texttt{scipy} (with \texttt{matplotlib} for optional plotting), installs in seconds via \texttt{pip} on Windows, Linux, macOS, and Google Colab, and is hosted openly at \url{https://github.com/durdiev15/inverse_pde_solver}.
\end{enumerate}

The rest of the paper is organized in plain, self-contained sections. Section~\ref{sec:math} summarizes the unified mathematical equation, kernels, boundary conditions, and observation types. Section~\ref{sec:method} explains the L1 finite-difference discretization and the backward discrete adjoint gradient in simple algebraic steps. Section~\ref{sec:usage} walks through the package layout and a complete Python quickstart example. Section~\ref{sec:benchmarks} tests \texttt{invheat} on exact analytical benchmarks, noisy data, and simultaneous $(q(t), f(t))$ inversion, and Section~\ref{sec:conclusion} outlines future directions.

\section{Mathematical Formulation}\label{sec:math}

On a spatial interval $x \in (0, L)$ and time interval $t \in (0, T]$, \texttt{invheat} solves direct and inverse problems for the unified 1D evolution equation
\begin{equation}\label{eq:master_pde}
\Dk u(x,t) - \kappa\,u_{xx}(x,t) + q(t)\,u(x,t) = F(x,t) + f(t)g(x),
\end{equation}
with thermal diffusivity $\kappa > 0$, initial temperature profile
\begin{equation}\label{eq:ic}
u(x,0) = \varphi(x), \qquad x \in [0, L],
\end{equation}
and general linear boundary conditions at $x_b \in \{0, L\}$:
\begin{equation}\label{eq:bcs}
\text{Dirichlet: } u(x_b, t) = g_b(t), \quad \text{or} \quad \text{Robin/Neumann: } a_b\,u(x_b, t) + b_b\,u_x(x_b, t) = g_b(t)\ (b_b \ne 0).
\end{equation}
Setting $a_b = 0, b_b = 1$ gives the standard Neumann flux condition $u_x(x_b, t) = g_b(t)$.

\subsection{Supported memory kernels}

The time operator $\Dk u$ in~\eqref{eq:conv_deriv} is written with a kernel of the form $k(t) = k_0\,\delta(t) + k_1(t)$, where $\delta(t)$ is the Dirac delta impulse ($k_0 \ge 0$) and $k_1(t)$ is a locally integrable memory tail:
\begin{equation}\label{eq:op_split}
(\Dk u)(x,t) = k_0\,\frac{\partial u(x,t)}{\partial t} + \int_0^t k_1(t-\tau)\,\frac{\partial u(x,\tau)}{\partial \tau}\,d\tau.
\end{equation}
Table~\ref{tab:kernels} lists the five kernel constructors built into \texttt{invheat}. For power-law kernels, the convolution weights have exact closed-form formulas; for arbitrary user-supplied functions \texttt{Kernel.custom(k\_func)}, \texttt{invheat} integrates the singular panel $[0, \Delta t]$ automatically using 140-level geometric dyadic subdivision with Gauss--Legendre quadrature so weak singularities such as $t^{-\alpha}$ remain accurate to machine precision.

\begin{table}[H]
\centering
\caption{Memory kernels available in \texttt{invheat.Kernel}.}
\label{tab:kernels}
\resizebox{\textwidth}{!}{%
\begin{tabular}{lll}
\hline
Constructor & Mathematical operator $\Dk u$ & Physical regime \\
\hline
\texttt{Kernel.classical(k0=1)} & $k_0\,\partial_t u$ & Standard Fourier heat diffusion \\
\texttt{Kernel.caputo(alpha, a=1)} & $\dfrac{a}{\Gamma(1-\alpha)}\displaystyle\int_0^t (t-\tau)^{-\alpha} u_\tau\,d\tau$ & Pure power-law subdiffusion ($0<\alpha<1$) \\
\texttt{Kernel.mobile\_immobile(k0, a, alpha)} & $k_0\,\partial_t u + a\,\partial_{0+,t}^\alpha u$ & Fast mobile + trapped immobile zones \\
\texttt{Kernel.tempered\_caputo(alpha, lam, a)} & $\dfrac{a}{\Gamma(1-\alpha)}\displaystyle\int_0^t e^{-\lambda(t-\tau)}(t-\tau)^{-\alpha} u_\tau\,d\tau$ & Subdiffusion with exponential cutoff $\lambda$ \\
\texttt{Kernel.custom(k\_func, k0=0)} & $k_0\,\partial_t u + \displaystyle\int_0^t k_{\mathrm{func}}(t-\tau)u_\tau\,d\tau$ & Any user-defined memory kernel \\
\hline
\end{tabular}%
}
\end{table}

\subsection{Supported inverse problems and sensor observations}

In the direct problem (\texttt{prob.solve\_direct()}), all coefficients $(q, f)$ are given and \texttt{invheat} computes $u(x,t)$. In an inverse problem, one or both time-dependent terms are unknown and recovered from extra sensor readings:
\begin{itemize}[leftmargin=1.6em]
  \item \texttt{solve\_q()}: Recover time-dependent reaction/cooling rate $q(t)$ from a time-series observation $L[u(\cdot,t)] = h(t)$.
  \item \texttt{solve\_f()}: Recover time-dependent source strength $f(t)$ (with known spatial footprint $g(x)$) from $L[u(\cdot,t)] = h(t)$.
  \item \texttt{solve\_qf()}: Simultaneously recover both $q(t)$ and $f(t)$ from two or more independent time-series observations $L_1[u(\cdot,t)] = h_1(t)$ and $L_2[u(\cdot,t)] = h_2(t)$.
\end{itemize}

{\sloppy Every spatial time-series sensor is represented in a unified way as a discrete inner product $\mathbf{c}^T \mathbf{u}^n \approx h(t_n)$ via seven factory methods on \texttt{Observation}: interior sensor \texttt{point(x0, data)} ($u(x_0,t)=h(t)$, often called IP1), weighted spatial average \texttt{integral(omega, data)} ($\int_0^L \omega(x)u(x,t)\,dx = h(t)$, IP2), boundary heat-flux sensors \texttt{flux\_left(data)} ($u_x(0,t)=h(t)$) and \texttt{flux\_right(data)} ($u_x(L,t)=h(t)$), wall thermometers under Neumann/Robin cooling \texttt{boundary\_left(data)} ($u(0,t)=h(t)$) and \texttt{boundary\_right(data)} ($u(L,t)=h(t)$), and \texttt{custom(c\_full, data)}.\par}

\section{Numerical Method in Plain Terms}\label{sec:method}

\subsection{Implicit L1 time stepping and $\mathcal{O}(N_x)$ Thomas solver}

We divide $[0,L]$ into $N_x$ equal intervals of width $\Delta x = L/N_x$ ($x_i = i\Delta x$) and $[0,T]$ into $N_t$ time steps of size $\Delta t = T/N_t$ ($t_n = n\Delta t$). On each step $[t_{j-1}, t_j]$, we approximate the time derivative inside the memory integral~\eqref{eq:op_split} by the finite difference $(u^j - u^{j-1})/\Delta t$. This standard L1 discretization yields
\begin{equation}\label{eq:L1_disc}
(\Dk u)(x_i, t_n) \approx \sum_{j=1}^n w_{n-j}\bigl(u_i^j - u_i^{j-1}\bigr), \qquad w_m := \frac{1}{\Delta t}\int_{m\Delta t}^{(m+1)\Delta t} k(s)\,ds.
\end{equation}
For the kernel $k(t) = k_0\delta(t) + a\,t^{-\alpha}/\Gamma(1-\alpha)$, the convolution weights have the simple closed form
\begin{equation}\label{eq:weights_closed}
w_0 = \frac{k_0}{\Delta t} + \frac{a\,\Delta t^{-\alpha}}{\Gamma(2-\alpha)}, \qquad
w_m = \frac{a\,\Delta t^{-\alpha}}{\Gamma(2-\alpha)}\Bigl[(m+1)^{1-\alpha} - m^{1-\alpha}\Bigr] \quad (m \ge 1).
\end{equation}

Approximating $\kappa u_{xx}$ by second-order central differences (with second-order ghost-node elimination for Neumann and Robin boundaries) produces, at every time level $n = 1, \dots, N_t$, a tridiagonal linear system for the active spatial unknowns $\mathbf{u}^n$:
\begin{equation}\label{eq:fwd_step}
A_n(q)\,\mathbf{u}^n = w_0\,\mathbf{u}^{n-1} - \sum_{j=1}^{n-1} w_{n-j}\bigl(\mathbf{u}^j - \mathbf{u}^{j-1}\bigr) + \mathbf{F}^n + f_n\,\mathbf{g} + \mathbf{b}_{\mathrm{bc}}^n,
\end{equation}
where $A_n(q) = (w_0 + q_n)I - L_{xx}$. Because $A_n$ is strictly diagonally dominant and tridiagonal, \texttt{invheat} solves~\eqref{eq:fwd_step} in $\mathcal{O}(N_x)$ operations using a lightweight Thomas algorithm without ever building dense matrices.

\subsection{Why the discrete adjoint makes inversion fast}

To recover an unknown parameter vector (for example $\mathbf{q} = [q_0, \dots, q_{N_t}]^T$), we minimize the regularized least-squares misfit
\begin{equation}\label{eq:cost_J}
J(\mathbf{q}) = \frac{1}{2}\sum_{n=0}^{N_t} \bigl(\mathbf{c}^T\mathbf{u}^n - h_n\bigr)^2 \Delta t + \mathcal{R}_\lambda(\mathbf{q}),
\end{equation}
where $\mathcal{R}_\lambda$ is a Tikhonov penalty with weight $\lambda \ge 0$: either $L^2$ ($\frac{\lambda}{2}\sum q_k^2\Delta t$), first-derivative $H^1$ ($\frac{\lambda}{2}\sum (\Delta q_k/\Delta t)^2\Delta t$), or second-derivative curvature $H^2$ ($\frac{\lambda}{2}\sum (\Delta^2 q_k/\Delta t^2)^2\Delta t$).

How do we get the gradient $\nabla_{\mathbf{q}} J$ needed by optimizers like Conjugate Gradient (\texttt{CG}), \texttt{L-BFGS-B}, or Gauss--Newton (\texttt{least\_squares})? If we nudged each parameter one at a time by finite differences, every iteration would require dozens of full forward PDE solves. Instead, introducing Lagrange multiplier vectors $\mathbf{p}^1, \dots, \mathbf{p}^{N_t}$ for the forward constraints~\eqref{eq:fwd_step} and differentiating backward from $k = N_t$ down to $k = 1$ gives the \emph{exact discrete adjoint system}:
\begin{align}
A_{N_t}^T\,\mathbf{p}^{N_t} &= \Delta t\,r_{N_t}\,\mathbf{c}, \label{eq:adj1}\\
A_k^T\,\mathbf{p}^k &= \Delta t\,r_k\,\mathbf{c} + \sum_{n=k+1}^{N_t} \bigl(w_{n-k-1} - w_{n-k}\bigr)\mathbf{p}^n, \qquad k = N_t-1, \dots, 1, \label{eq:adj2}
\end{align}
where $r_k = \mathbf{c}^T\mathbf{u}^k - h_k$ is the sensor residual. Once $\mathbf{p}^1, \dots, \mathbf{p}^{N_t}$ are computed in a single backward sweep, the exact gradients with respect to $q(t)$ and $f(t)$ follow immediately:
\begin{equation}\label{eq:exact_grads}
\frac{\partial J_{\mathrm{misfit}}}{\partial q_k} = -(\mathbf{p}^k)^T \mathbf{u}^k, \qquad
\frac{\partial J_{\mathrm{misfit}}}{\partial f_k} = (\mathbf{p}^k)^T \mathbf{g}.
\end{equation}
Finally, to prevent high-frequency grid noise from leaking into the unknown function, \texttt{invheat} represents time-dependent unknowns on a coarse linear spline basis of $K+1$ nodes ($\mathbf{q} = W\mathbf{q}_c$ with $K \ll N_t$), mapping gradients via $\nabla_{\mathbf{q}_c} J_{\mathrm{misfit}} = W^T \nabla_{\mathbf{q}} J_{\mathrm{misfit}}$.

\section{Software Architecture and How to Use \texttt{invheat}}\label{sec:usage}

\begin{figure}[H]
  \centering
  \includegraphics[width=0.98\textwidth]{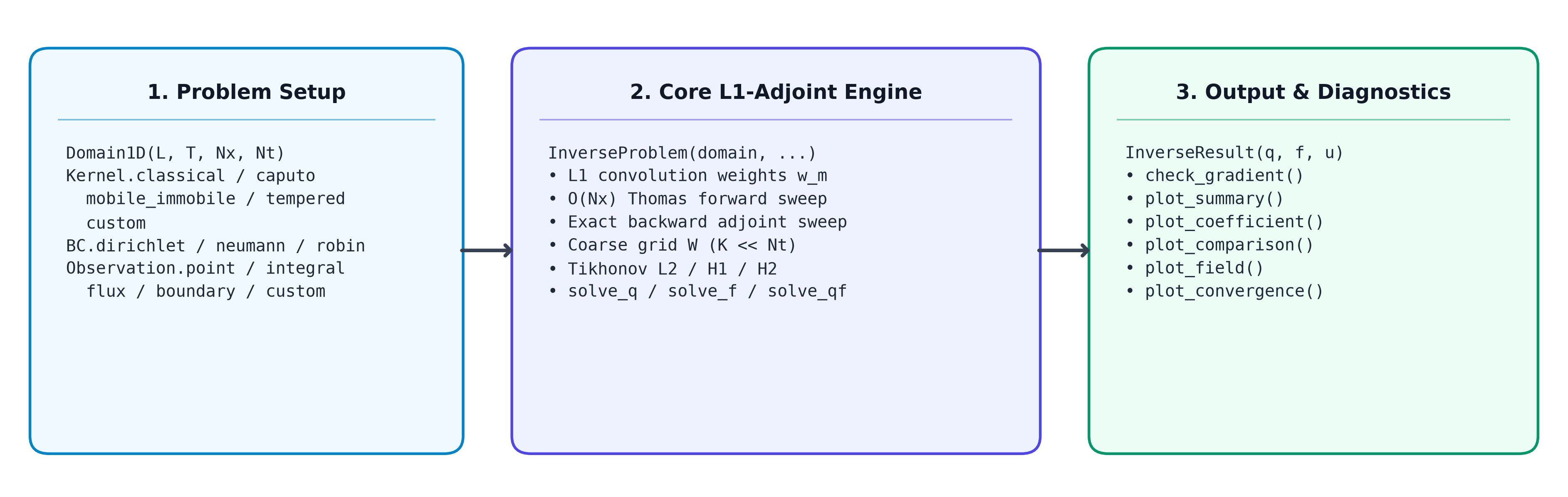}
  \caption{Three-stage user workflow and internal architecture of \texttt{invheat}.}
  \label{fig:arch}
\end{figure}

Figure~\ref{fig:arch} shows the three-stage workflow of \texttt{invheat}. The codebase is organized into eight small, readable modules under \texttt{invheat/}: \texttt{domain.py}, \texttt{kernels.py}, \texttt{bcs.py}, \texttt{observations.py}, \texttt{forward.py}, \texttt{adjoint.py}, \texttt{solver.py}, and \texttt{plotting.py}.

\subsection{Installation and quickstart}

The package requires Python 3.9+ with \texttt{numpy}, \texttt{scipy}, and \texttt{matplotlib}, and installs in one command via \texttt{pip install git+https://github.com/durdiev15/inverse\_pde\_solver.git} (including inside Google Colab). Below is a complete script that recovers $q(t) = 1 + 0.5\sin(\pi t)$ in a pure Caputo fractional diffusion equation ($\alpha = 0.5$) from a single interior temperature sensor at $x_0 = \pi/2$, and plots a three-panel publication summary:

\begin{lstlisting}[style=pycode]
import numpy as np
from scipy.special import gamma
from invheat import Domain1D, Kernel, BC, Observation, InverseProblem, plot_summary

alpha = 0.5
dom = Domain1D(L=np.pi, T=1.0, Nx=60, Nt=160)
h_data = 1.0 + dom.t**(1.0 + alpha)

def F_source(x, t):
    q_ex = 1.0 + 0.5 * np.sin(np.pi * t)
    return (gamma(2.0 + alpha) * t + (1.0 + q_ex) * (1.0 + t**(1.0 + alpha))) * np.sin(x)

prob = InverseProblem(
    domain=dom,
    kernel=Kernel.caputo(alpha=alpha, a=1.0),
    bc_left=BC.dirichlet(0.0),
    bc_right=BC.dirichlet(0.0),
    phi=lambda x: np.sin(x),
    F=F_source,
    obs=Observation.point(x0=0.5 * np.pi, data=h_data),
    kappa=1.0,
)

res = prob.solve_q(q0=1.0, K=20, reg="H2", reg_alpha=1e-7, method="least_squares")
plot_summary(res, q_exact=lambda t: 1.0 + 0.5 * np.sin(np.pi * t), save_path="caputo_summary.png")
\end{lstlisting}

Switching to other inverse problems uses the same interface: for example, calling \texttt{prob.solve\_f(...)} recovers a time-dependent heat source $f(t)$, and passing two observations to \texttt{prob.solve\_qf(...)} recovers $(q(t), f(t))$ jointly. An interactive notebook (\texttt{invheat.ipynb}) containing worked examples across Dirichlet, Neumann, and Robin boundaries, custom memory kernels, boundary flux sensors, noisy data, and joint $(q,f)$ inversion is included in the repository.

\section{Verification and Numerical Benchmarks}\label{sec:benchmarks}

\subsection{Adjoint gradient verification and forward convergence}

Before trusting any optimization result, it is essential to verify that the backward adjoint equations~\eqref{eq:adj1}--\eqref{eq:exact_grads} produce the exact derivative of the discrete forward solver. The built-in method \texttt{prob.check\_gradient()} compares the adjoint gradients against central finite differences with step $\varepsilon = 10^{-6}$. Table~\ref{tab:grad_check} reports the maximum relative discrepancy on a $50 \times 80$ grid across four memory kernels (including mixed Dirichlet--Robin boundary conditions and integral observations): in all cases, the discrete adjoint matches finite differences to $10^{-8}$--$10^{-9}$.

\begin{table}[H]
\centering
\small
\caption{Relative discrepancy between exact discrete adjoint gradients and central finite differences ($\varepsilon = 10^{-6}$, $N_x = 50$, $N_t = 80$).}
\label{tab:grad_check}
\begin{tabular}{lcc}
\hline
Memory kernel & $\nabla_q J$ rel.\ diff. & $\nabla_f J$ rel.\ diff. \\
\hline
Classical ($k_0=1, a=0$) & $1.63 \times 10^{-8}$ & $1.49 \times 10^{-8}$ \\
Pure Caputo ($\alpha=0.5$) & $1.20 \times 10^{-8}$ & $1.05 \times 10^{-8}$ \\
Mobile/Immobile ($k_0=1, a=1, \alpha=0.5$) & $8.21 \times 10^{-9}$ & $1.01 \times 10^{-8}$ \\
Tempered Caputo ($\alpha=0.5, \lambda=1$) & $1.06 \times 10^{-8}$ & $1.31 \times 10^{-8}$ \\
\hline
\end{tabular}
\end{table}

\begin{figure}[H]
  \centering
  \includegraphics[width=0.62\textwidth]{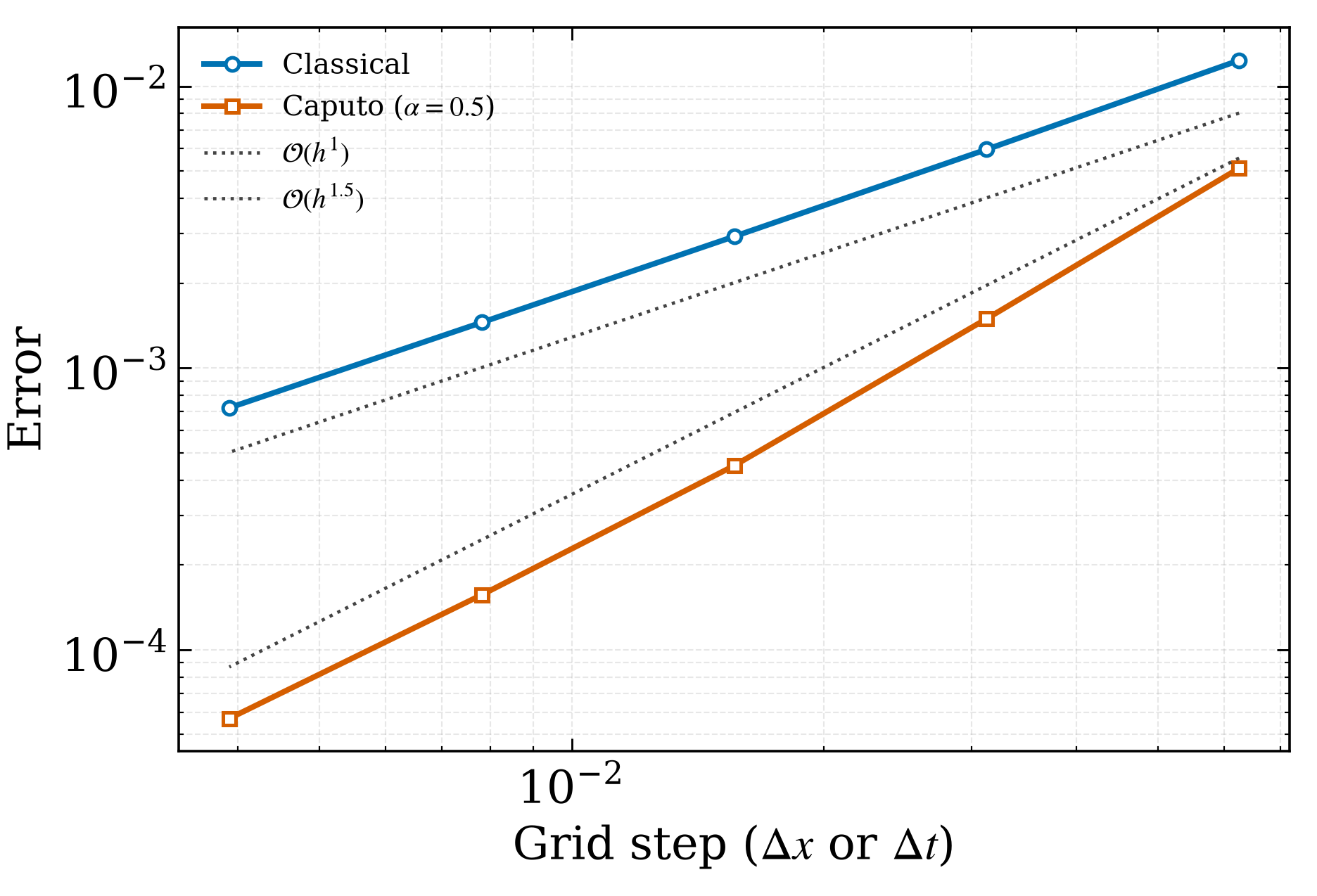}
  \caption{Maximum space-time error of \texttt{solve\_direct()} under simultaneous spatial and temporal grid refinement ($N_x = N_t \in \{16, 32, 64, 128, 256\}$).}
  \label{fig:conv}
\end{figure}

Figure~\ref{fig:conv} verifies the forward solver convergence rate as $\Delta t$ and $\Delta x$ are refined simultaneously from $N_x = N_t = 16$ up to $256$, confirming the expected $\mathcal{O}(\Delta t)$ convergence for implicit Euler in the classical limit and $\mathcal{O}(\Delta t^{2-\alpha}) = \mathcal{O}(\Delta t^{1.5})$ L1 accuracy for Caputo subdiffusion at $\alpha = 0.5$.

\subsection{Recovering $q(t)$ across four memory-kernel families}

\begin{figure}[H]
  \centering
  \includegraphics[width=0.95\textwidth]{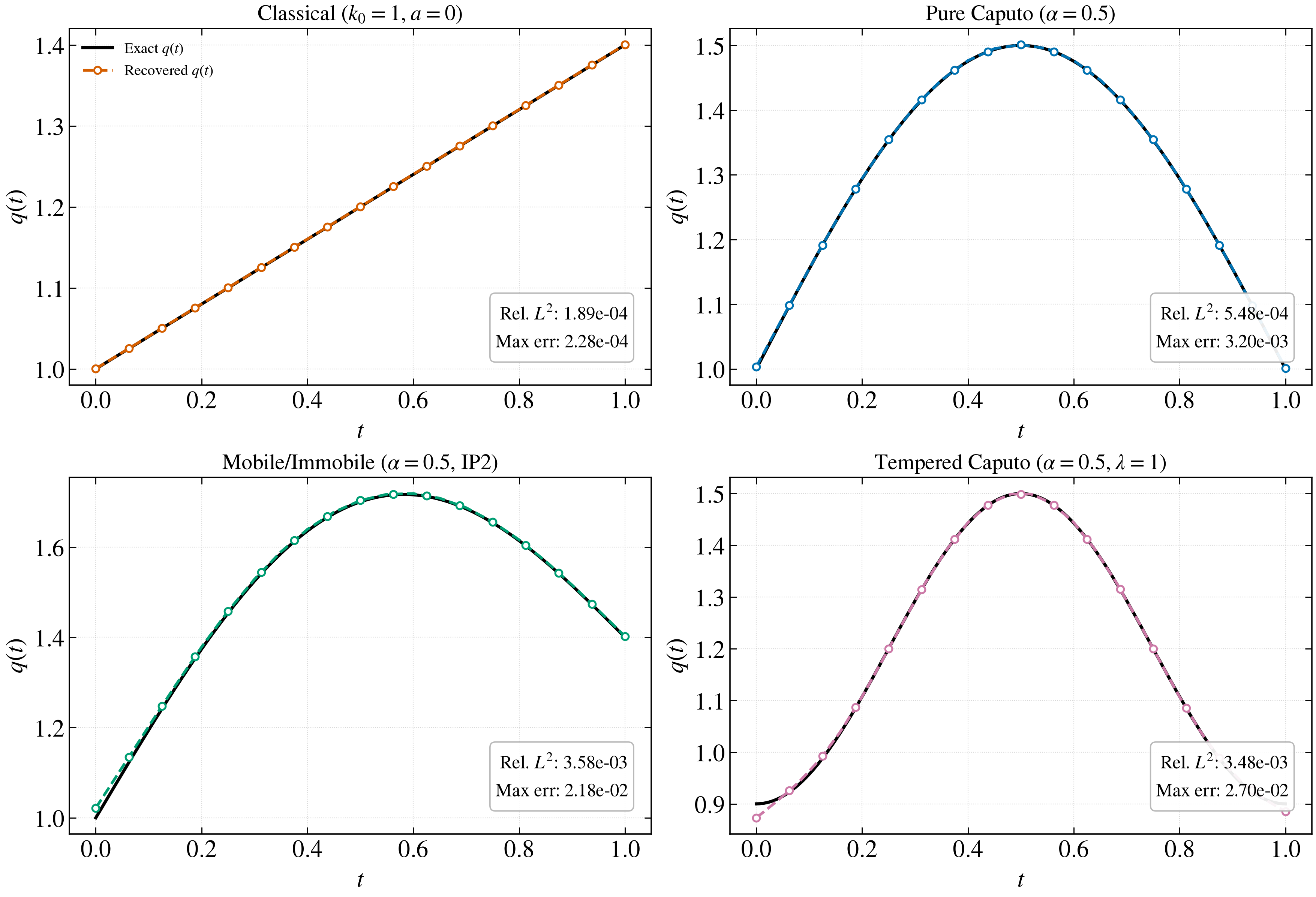}
  \caption{Benchmark recovery of time-dependent coefficient $q(t)$ across four memory-kernel families on a $60 \times 160$ grid (each solve completes in under $0.7\,$s on a standard laptop CPU).}
  \label{fig:kernels_q}
\end{figure}

Figure~\ref{fig:kernels_q} tests \texttt{solve\_q} ($N_x = 60$, $N_t = 160$, $\lambda = 10^{-7}$) on four distinct analytical benchmarks covering linear, sinusoidal, and asymmetric profiles across four kernel types:
\begin{enumerate}[leftmargin=1.8em]
  \item Classical ($k_0=1, a=0$, pointwise IP1 at $x_0 = \pi/2$): $q(t) = 1 + 0.4t$, relative $L^2$ error $1.89 \times 10^{-4}$ (max error $2.28 \times 10^{-4}$), runtime $0.59\,$s.
  \item Pure Caputo ($\alpha = 0.5$, pointwise IP1): $q(t) = 1 + 0.5\sin(\pi t)$, relative $L^2$ error $5.48 \times 10^{-4}$ (max error $3.20 \times 10^{-3}$), runtime $0.69\,$s.
  \item Mobile/Immobile ($k_0=1, a=1, \alpha = 0.5$, integral IP2 with $\omega(x) = x(\pi-x)$): $q(t) = 1 + 0.4t + 0.5\sin(\pi t)$, relative $L^2$ error $3.58 \times 10^{-3}$ (max error $2.18 \times 10^{-2}$), runtime $0.67\,$s.
  \item Tempered Caputo ($\alpha = 0.5, \lambda = 1$, pointwise IP1, Gauss--Legendre quadrature): $q(t) = 1.2 - 0.3\cos(2\pi t)$, relative $L^2$ error $3.48 \times 10^{-3}$ (max error $2.70 \times 10^{-2}$), runtime $0.66\,$s.
\end{enumerate}

\subsection{Stabilizing noisy measurements with $H^2$ Tikhonov regularization}

\begin{figure}[H]
  \centering
  \includegraphics[width=0.70\textwidth]{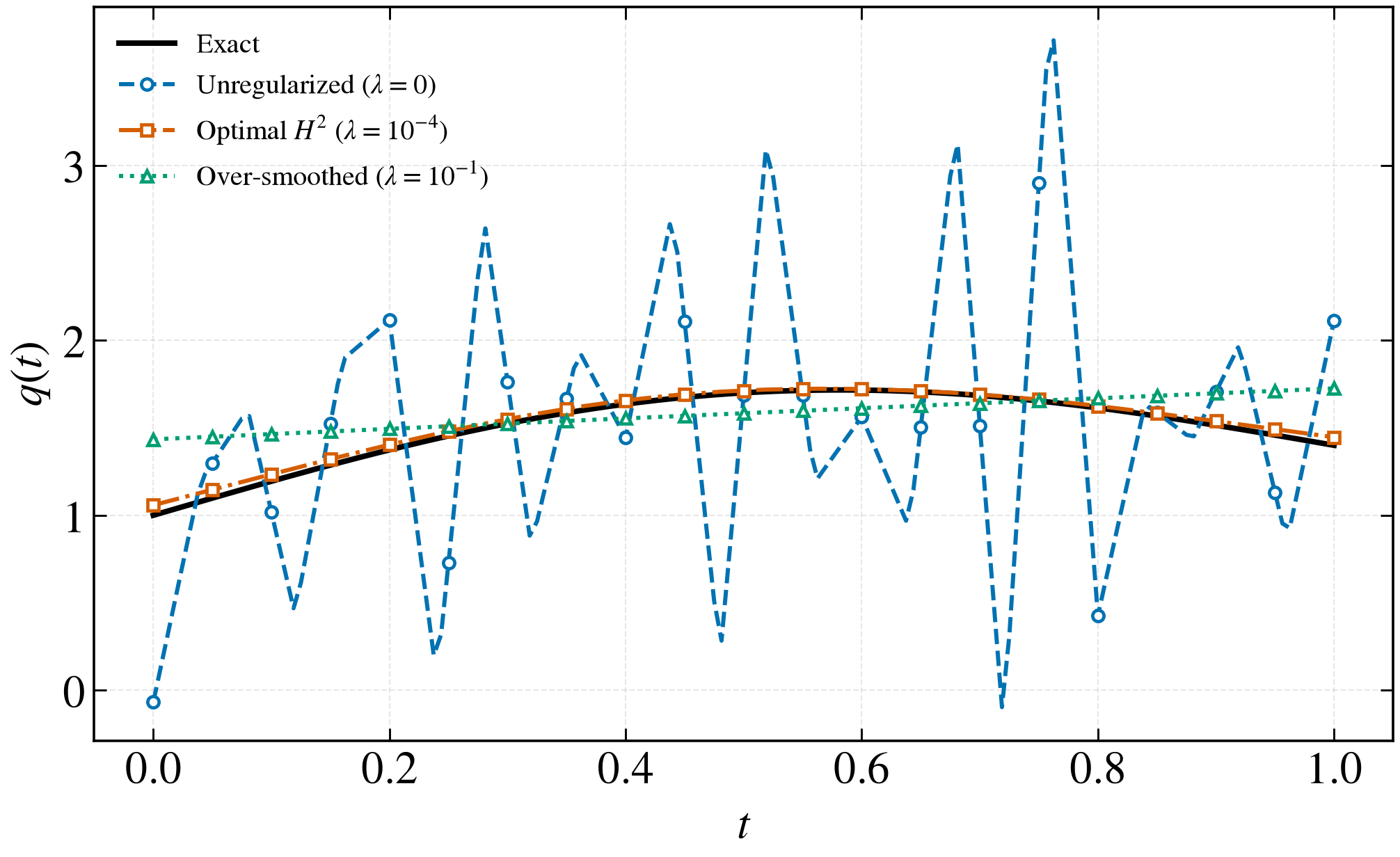}
  \caption{Effect of $H^2$ Tikhonov regularization on mobile/immobile $q(t)$ recovery under $5\%$ relative measurement noise.}
  \label{fig:noise}
\end{figure}

Real experimental sensors always carry noise. To test noise stability, we perturb the integral sensor measurement $h(t)$ of the mobile/immobile benchmark by $5\%$ relative uniform random noise, $h^\delta(t_n) = h(t_n)(1 + 0.05\,\varepsilon_n)$ with $\varepsilon_n \sim U[-1,1]$, and compare three settings of the $H^2$ regularization parameter $\lambda$ using \texttt{plot\_comparison}. As shown in Figure~\ref{fig:noise}, turning off regularization ($\lambda = 0$) amplifies the $5\%$ sensor jitter into severe oscillations with relative $L^2$ error $4.25 \times 10^{-1}$ (max error $2.07$). Setting $\lambda = 10^{-4}$ suppresses the oscillations cleanly and cuts the relative $L^2$ error by a factor of $25$ down to $1.72 \times 10^{-2}$ (max error $5.79 \times 10^{-2}$), whereas an overly strong penalty ($\lambda = 10^{-1}$) flattens the curve into a straight line (relative $L^2$ error $1.12 \times 10^{-1}$).

\subsection{Simultaneous $(q(t), f(t))$ recovery from two sensors}

\begin{figure}[H]
  \centering
  \includegraphics[width=0.90\textwidth]{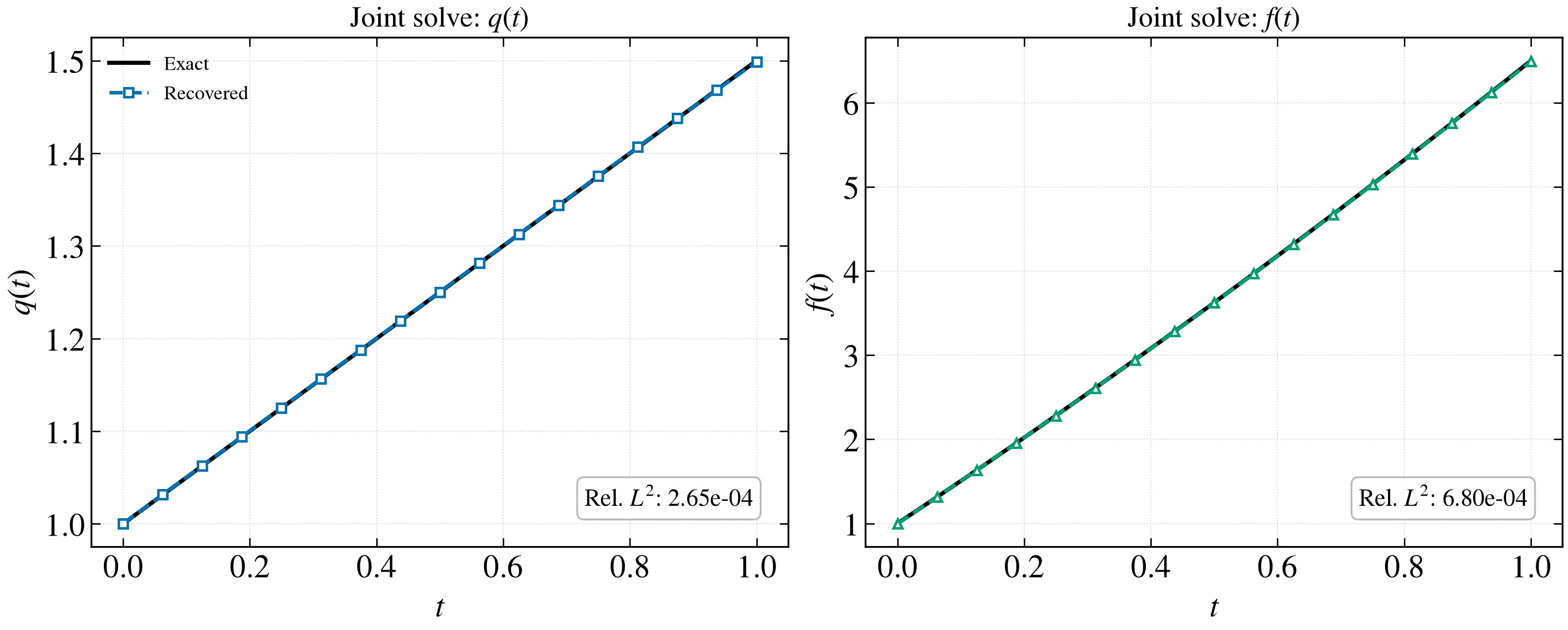}
  \caption{Simultaneous recovery of $(q(t), f(t))$ from two concurrent observations via \texttt{solve\_qf}.}
  \label{fig:qf_joint}
\end{figure}

Figure~\ref{fig:qf_joint} illustrates multi-parameter inversion with \texttt{solve\_qf}, which simultaneously recovers both $q(t) = 1 + 0.5t$ and $f(t) = 1 + (4 + q(t))t$ from two concurrent observations---an interior thermometer at $x_0 = \pi/2$ and an integral sensor $\int_0^\pi u(x,t)\sin(2x)\,dx$---reaching relative $L^2$ errors of $2.65 \times 10^{-4}$ in $q(t)$ and $6.80 \times 10^{-4}$ in $f(t)$.

\section{Conclusions and Future Work}\label{sec:conclusion}

We have introduced \texttt{invheat}, a compact, open-source Python library that brings theoretical inverse problems for classical and generalized fractional heat equations into an accessible, fast numerical tool. By combining L1 convolution weights, $\mathcal{O}(N_x)$ Thomas tridiagonal sweeps, exact backward discrete adjoint gradients, coarse spline parameterization, and Tikhonov regularization, \texttt{invheat} solves a broad class of time-dependent coefficient and source identification problems in less than a second on a laptop CPU.

Future releases of \texttt{invheat} will extend the discrete adjoint engine to spatially dependent coefficients, 2D and 3D spatial geometries, automatic regularization parameter selection (such as discrepancy principle and L-curve routines), and GPU/CUDA and MPI acceleration for large-scale simulations.

\section*{Code Availability}

The \texttt{invheat} source code (MIT License), automated test suite, and interactive Jupyter notebook (\texttt{invheat.ipynb}) are openly available at:
\begin{center}
  \url{https://github.com/durdiev15/inverse_pde_solver}
\end{center}


\end{document}